\documentclass[a4paper,11pt,twoside,reqno]{amsart}

\usepackage[a4paper,margin=1.15in]{geometry}

\usepackage{amsmath}
\usepackage{amssymb}
\usepackage{amsthm}
\usepackage[dvipsnames]{xcolor}
\usepackage{tikz-cd}
\usepackage{enumitem}
\usepackage[T1]{fontenc}
\usepackage[utf8]{inputenc}
\usepackage[british]{babel}
\usepackage{microtype}
\microtypesetup{expansion=false}
\numberwithin{equation}{section}
\usepackage{hyperref}
\hypersetup{
  colorlinks=true,
  linkcolor=NavyBlue,
  citecolor=TealBlue,
  filecolor=NavyBlue,
  urlcolor=magenta,
  pdftitle={Complete curves in configuration spaces of curves},
  pdfauthor={Xi Chen, Frank Gounelas, John Christian Ottem},
  pdflang={en-GB}
}
\usepackage{bookmark}
\usepackage{aliascnt}
\usepackage[capitalise,noabbrev,nameinlink]{cleveref}

\newcommand{\doilink}[1]{\href{https://doi.org/#1}{\texttt{doi:\detokenize{#1}}}}
\newcommand{\CC}{\mathbb C}
\newcommand{\PP}{\mathbb P}
\newcommand{\cO}{\mathcal O}
\DeclareMathOperator{\Aut}{Aut}
\DeclareMathOperator{\Pic}{Pic}
\DeclareMathOperator{\id}{id}
\newcommand{\QQ}{\mathbb Q}

\newtheorem{thm}{Theorem}[section]
\newaliascnt{prop}{thm}
\newtheorem{prop}[prop]{Proposition}
\aliascntresetthe{prop}
\newaliascnt{lem}{thm}
\newtheorem{lem}[lem]{Lemma}
\aliascntresetthe{lem}
\newaliascnt{cor}{thm}
\newtheorem{cor}[cor]{Corollary}
\aliascntresetthe{cor}
\crefname{thm}{Theorem}{Theorems}
\crefname{prop}{Proposition}{Propositions}
\crefname{lem}{Lemma}{Lemmas}
\crefname{cor}{Corollary}{Corollaries}
\theoremstyle{definition}
\newaliascnt{defn}{thm}

\aliascntresetthe{defn}
\theoremstyle{remark}
\newaliascnt{rem}{thm}

\aliascntresetthe{rem}
\newaliascnt{exmp}{thm}
\newtheorem{exmp}[exmp]{Example}
\aliascntresetthe{exmp}
\crefname{defn}{Definition}{Definitions}
\crefname{rem}{Remark}{Remarks}
\crefname{exmp}{Example}{Examples}

\title{Complete subvarieties in configuration spaces}

\author{Xi Chen}
\address{632 Central Academic Building, University of Alberta, Edmonton, Alberta T6G 2G1, Canada}
\email{xichen@math.ualberta.ca}

\author{Frank Gounelas}
\email{fgounelas@gmail.com}

\author{John Christian Ottem}
\address{Department of Mathematics, University of Oslo, Box 1053, Blindern, 0316 Oslo, Norway}
\email{johnco@math.uio.no}

\date{}

\begin{document}
\raggedbottom

% In characteristic $0$, the idea is to vary a map $C\to\PP^1$ in a complete family and follow one point over each of $n$ distinct values. We obtain this family by moving a section of a ruled surface in its Hilbert scheme.
\begin{abstract}
We show that for any smooth projective curve of genus at least 2, the configuration space of $n$ distinct points $F(C,n)$ is covered by complete curves. Over $\CC$, this implies that every holomorphic function on $F(C,n)$ is constant.
\end{abstract}

\maketitle

\section{Introduction}
Let $C$ be a smooth projective curve over an algebraically closed field $k$. 
In this paper, we study complete subvarieties of the configuration space of $n$ ordered points on $C$,
$$
 F(C,n)=\{(x_1,\ldots,x_n)\in C^n \mid x_i\ne x_j
            \text{ for }i\ne j\}.
$$Our main result is the following.

\begin{thm}\label{thm:main}
Let $C$ be a smooth projective curve of genus $g\ge2$ and let $n\ge2$. Then $F(C,n)$ is covered by projective curves.
\end{thm}That is, every point of $F(C,n)$ lies on a projective curve. This means that any $n$ points on $C$ can be moved in a complete 1-dimensional family with no collisions. 

Each such curve must project surjectively onto each factor of $C^n$. Indeed, each 
projection $F(C,n)\to C$ is an affine morphism. For the same reason, $F(C,n)$ contains no complete surfaces, so complete curves are the most one can hope for.

% \begin{thm}\label{thm:main}
% Let $C$ be a smooth projective curve of genus $g\ge 2$, and let $n\ge 2$. Given $P\in F(C,n)$, there exists an integral projective curve $Z\subset F(C,n)$ through $P$ such that each coordinate projection $Z\to C$ is surjective.
% \end{thm}

% \begin{thm}\label{thm:main}
% Let $C$ be a curve of genus $g\ge2$ and let $n\ge2$. Then every point of $F(C,n)$ lies on an integral projective curve $Z\subset F(C,n)$ for which each coordinate projection $Z\to C$ is surjective.
% \end{thm}
The conclusion of Theorem \ref{thm:main} also holds for the unordered configuration space of $n$ points, by taking images under the quotient morphism $F(C,n)\to F(C,n)/S_n$.

The reason for restricting to $g\ge 2$ has to do with the positivity of the diagonal divisors on $C^n$. For $C=\PP^1$, the diagonal $\Delta\subset \PP^1\times \PP^1$ is ample, and $F(C,2)=C\times C-\Delta$ is affine, so it contains no complete curves. For $g=1$ the diagonal is nef, but $F(C,n)$ does contain special complete curves, e.g., graphs of translations $C\to C$. For $g\ge 2$, the difference map $C\times C
\to \Pic^0(C)$ contracts the diagonal, so taking inverse images of divisors in $\Pic^0(C)$ avoiding $0$ gives complete curves through any point of $F(C,2)$ (see \cite{CG26,LO18}). 

For $n\ge 3$, the sum of the diagonals is not contractible \cite{CG26}, so the previous argument does not work for producing complete curves. For $n=3$, Faber and Looijenga \cite[Question~11.2]{FL99} asked for which curves $C$ the space $F(C,3)$ contains a complete curve, and until now the only known examples were for special curves.  Over $\CC$, Chen and Salter \cite[Theorem~6.3]{CS26} show that the normalisation $T$ of any complete curve in $F(C,n)$ satisfies $n\le 4g(T)g(C)$. 

% The main idea of the construction in \cref{thm:main} is to vary a morphism $f_t\colon C\to\PP^1$ in a complete one-parameter family $T$. If the values $b_i=f_{t_0}(x_i)$ at a given $(x_1,\ldots,x_n)\in F(C,n)$ are pairwise distinct for some $t_0\in T$, then the fibres $f_t^{-1}(b_i)$ as $t$ varies trace a complete curve in $F(C,n)$ through $(x_1,\ldots,x_n)$. To obtain such a family, we consider an \'etale double cover $\pi\colon X\to C$ and a general $L\in\Pic^g(X)$, so that the ruled surface $\PP(\pi_*L)\to C$ admits both a second fibration $h\colon\PP(\pi_*L)\to\PP^1$ (with a copy of $X$ as a fibre) and a complete curve $s_t\colon C\to\PP(\pi_*L)$. Then set $f_t=h\circ s_t$.

The idea of the proof of \cref{thm:main} is as follows. For a given point $(c_1,\ldots,c_n)\in F(C,n)$, we construct a smooth projective curve $T$ and a morphism $f\colon T\times C\to \PP^1$ which is nonconstant on every fibre of each projection. Let $t_0\in T$ be such that the $n$ points $b_i=f(t_0,c_i)$ are different. The conditions $f(t,x_i)=b_i$ then 
define a complete curve in $T\times C^n$ through $(t_0,c_1,\ldots,c_n)$. Along this curve, the $x_1,\ldots,x_n$ vary and they remain different because they map to different points in $\PP^1$ under $f(t,-)$. Projecting to $C^n$, we obtain the required curve in $F(C,n)$. 

The main difficulty is to construct the morphism $f$. 
For this, we use a geometric construction involving a projective bundle over $C$. This is carried out in characteristic 0 in \cref{sec:geometric}. In positive characteristic, a different argument based on Keel's semiampleness theorem is given in \cref{sec:charp}.

In Section \ref{sec:applications}, we give two applications of the above result. The first is to a question of Takhtajan (see \cite[Remark~1.10]{CG26}) on holomorphic functions on configuration spaces.

\begin{cor}\label{cor:holo}
Let $X$ be a smooth projective connected complex variety of positive dimension, and let $n\ge2$. Every holomorphic function on $F(X,n)^{\mathrm{an}}$ is constant if and only if either $\dim X\ge2$, or $X$ is a curve of genus at least $2$.
\end{cor}
For curves of genus at least $2$, the constancy of regular functions was also proven in \cite[Remark~4.3]{BSV26}.

In another direction, which was the initial motivation of Faber--Looijenga, let $M_{g,n}\to M_g$ be the forgetful morphism between the coarse moduli spaces of smooth pointed curves, for $g\ge2$ and $n\ge1$. We show in \cref{cor:moduli} that every point of $M_{g,n}$ lies on a complete curve contained in a fibre of this morphism.

Finally, in \cref{sec:higher} we give some general observations for the higher-dimensional case, studying in particular when  $F(X,n)$ is covered by complete subvarieties of dimension $d=\dim X$. If $d\ge3$ and $n\ge3$ this follows from a simple construction using products, whereas for surfaces or for $n=2$ the general question seems genuinely hard.

\medskip

\noindent {\bf Notation}. The base field $k$ is algebraically closed. A variety is an integral separated scheme of finite type
over $k$, and a curve is a variety of dimension $1$.
By a complete subvariety we mean a closed subvariety
which is proper over $k$. We use the convention that $\PP(E)$ parametrises rank-1 quotients of $E$.

\section{Construction of the complete curves}\label{sec:geometric}
In this section $k$ has  characteristic $0$ and $C$ is a smooth projective curve of genus $g\ge2$. We will use the following criterion  for constructing complete curves.
\begin{prop}\label{prop:fibers}
Let $T$ be a smooth projective curve and let
$f\colon T\times C\to\PP^1_k$ be a morphism which is nonconstant when restricted to every fibre $\{t\}\times C$ and $T\times\{x\}$. Suppose $(c_1,\ldots,c_n)\in F(C,n)$ and that the morphisms $f(-,c_i)\colon T\to\PP^1_k$ are different. Then there is a projective curve
in $F(C,n)$ through $(c_1,\ldots,c_n)$.
\end{prop}

\begin{proof}
Write $f_t(x)=f(t,x)$. Two different morphisms $T\to\PP^1_k$ agree at only finitely many points of $T$, so there is a $t_0\in T$ for which the points $b_i=f_{t_0}(c_i)$ are different. Consider the closed subset
$$
 V=\{(t,x_1,\ldots,x_n)\in T\times C^n\mid
              f_t(x_i)=b_i\text{ for }1\le i\le n\}.
$$
The first projection $p_T\colon V\to T$ is projective with finite fibres, since
$$
p_T^{-1}(t)=f_t^{-1}(b_1)\times\cdots\times f_t^{-1}(b_n).
$$
As $V$ is locally cut out by $n$ equations in a variety of dimension $n+1$, every irreducible component of $V$ is a projective curve mapping onto $T$.

Let $W\subset V$ be an irreducible component containing $(t_0,c_1,\ldots,c_n)$ and let $Z\subset C^n$ be its image under the projection $W\to C^n$. 
Since $W\to T$ is surjective, the coordinate $x_1$ cannot be constant on $W$, for otherwise $f(t,c_1)=b_1$ for every $t\in T$. Hence $Z$ is a projective curve.
Moreover, $Z\subset F(C,n)$. Indeed, if  $(t,x_1,\ldots,x_n)\in W$ and $x_i=x_j$ for some $i\ne j$, then $b_i=f_t(x_i)=f_t(x_j)=b_j$, which this doesn't happen by our choice of $t_0$. Hence $Z$ is the required curve.
\end{proof}

Finding morphisms from a product $T\times C$ to $\PP^1_k$ is rather delicate. For instance, a general pencil of hyperplane sections of $T\times C$ will have base points. To construct them, the main idea is to restrict a morphism $h\colon\PP(E)\to\PP^1_k$ to a complete family of sections of a projective bundle $p\colon\PP(E)\to C$.

Fix a point $(c_1,\ldots,c_n)\in F(C,n)$. We will construct a rank $2$ vector bundle $E$ on $C$ and morphisms fitting into the diagram
$$
\begin{tikzcd}
 T\times C \arrow[r,"s"] \arrow[dr,"{\operatorname{pr}_C}"']
   & \PP(E) \arrow[r,"h"] \arrow[d,"p"] & \PP^1_k \\
   & C &
\end{tikzcd}
$$Here $s_t=s(t,-)$ is a section of $p$ for each $t\in T$. The morphism $f$ of \cref{prop:fibers} will be $f=h\circ s$.

We first explain how to obtain a complete family of sections of $p$. The idea is to take a section of minimal self-intersection, so that it cannot degenerate into a section
together with some fibres. 
By Nagata's theorem \cite{nagata}, every projective bundle $\PP(E)\to C$ has a section of
self-intersection $\le g$. We will choose $E$ so that the minimum is exactly $g$.

A section $D\subset \PP(E)$ with $D^2=g$  moves in a positive-dimensional family. Indeed, the Hilbert scheme of $\PP(E)$ at $[D]$ has dimension at least 
$$
\chi(D,N_{D|\PP(E)})=D^2+1-g=1.
$$Now choose a projective curve in the Hilbert scheme through $[D]$ and let $T$ be its normalisation. Let $\mathcal D\subset T\times\PP(E)$ be the pullback of the universal family and write $D_t$ for the fibre over $t\in T$. A general member $D_t$ is irreducible and smooth  and it has degree $1$ over $C$, so it is again a section. We claim that in fact every $D_t$ is a section. By flatness, $\mathcal D$ is the scheme-theoretic closure of its generic fibre.
It is therefore an integral surface on the smooth threefold $T\times\PP(E)$, hence Cartier. As it contains no fibre
$\{t\}\times\PP(E)$, each $D_t$ is an effective Cartier divisor on $\PP(E)$. Since $D_t$ is numerically equivalent to $D$, it has intersection number 1 with every fibre of $p$, so it consists of a section $D'$ plus possibly a union of $a\ge 0$ fibres. However, $g=D_t^2=(D')^2+2a\ge g+2a,$ so $a=0$. Hence every $D_t$ is a section.

In this situation, we have $\mathcal D\simeq T\times C$ via the map $(t,z)\mapsto(t,p(z))$. Indeed, this map restricts to an isomorphism $D_t\to C$ for each $t$, so it is proper with finite fibres and birational, hence an isomorphism because $T\times C$ is smooth. 

With this identification, the second projection $\mathcal D\to \PP(E)$ gives a map
$$
s\colon T\times C\to \PP(E)
$$
such that $s_t(C)=D_t$ for every $t\in T$.

\bigskip

We now construct $E$ and $h$. To apply \cref{prop:fibers}, we want the morphisms $f(-,c_i)\colon T\to\PP^1$ to be different. To ensure this, we will arrange that their fibres over $(0:1)$ are disjoint. Geometrically, this means that every section $D_t$ should meet $h^{-1}(0:1)$ over at most one of the points $c_1,\ldots,c_n$.

We begin by constructing a curve $B\subset \PP(E)$ which will be the support of this fibre.

Choose a connected \'etale double cover $\pi\colon B\to C$ with covering involution $\iota$. For $L\in\Pic^g(B)$, the rank 2 bundle will be $E=\pi_*L$. Then $B$ embeds in $\PP(E)$. To see this, note that the quotient $\pi^*E=L\oplus\iota^*L\to L\to 0$ defines a morphism $j\colon B\to\PP(E)$ over $C$. This is injective, since the two points of $B$ above $x\in C$ correspond to the two coordinate quotients of $E_x$. The differential of $j$ is also injective, since $p\circ j=\pi$ is \'etale, so $j$ is a closed embedding.  We may therefore view $B\subset \PP(E)$, sitting as a bisection of $p$.

By Riemann--Hurwitz, $B$ has genus $2g-1$, so Riemann--Roch and $\chi(C,E)=\chi(B,L)$ show that $\deg E=g$.

% We will choose the line bundle $L$ so that a multiple of $B$ is a fibre of a morphism
% $h\colon\PP(E)\to\PP^1_k$, say over $(0:1)$. For $f=h\circ s$ we will then have
% $
% f(t,c_i)=(0:1)$ if and only if $s_t(c_i)\in B$. If two of the maps $f(-,c_i)$ and $f(-,c_j)$ coincide and
% are nonconstant, then for some $t\in T$ the section $D_t$ meets $B$ over both $c_i$ and $c_j$. We will choose $L$ so that this cannot happen.

Let $D\subset \PP(E)$ be a section corresponding to a quotient $E\to Q\to 0$, and let $M$ be the kernel.
Since $D$ is the zero locus of the composition $p^*M\to  p^*E\to \cO_{\PP(E)}(1)$, we have
$$
\cO_{\PP(E)}(D)=\cO_{\PP(E)}(1)\otimes p^*M^{-1}.
$$
This restricts to  $\cO_D(D)=Q\otimes M^{-1}$ on $D$ and  $\cO_B(D)=L\otimes\pi^*M^{-1}$ on $B$.
In particular, $D\cap B$ is an effective divisor in $|L\otimes\pi^*M^{-1}|$. Taking degrees we get
\begin{equation}\label{dasirvniewnnwien}
D^2=D\cdot B=g-2\deg M.
\end{equation}
We claim that a general $L\in\Pic^g(B)$ has the following two properties.
\begin{enumerate}[label=(\arabic*)]
\item Every section of $p$ has self-intersection $\ge g$.
\item Every section of self-intersection $g$ meets $B$ over at most
one of the $c_1,\ldots,c_n$.
\end{enumerate}
If (1) fails, there is a section $D$ with $D^2<g$, so by \eqref{dasirvniewnnwien}, we have $e=\deg M\ge1$. Let $A=D\cap B$. Then $A$ is an effective divisor of degree $g-2e$ in $|L\otimes\pi^*M^{-1}|$, and
$$
L\simeq\pi^*M\otimes\cO_B(A),
$$

If (2) fails, then there is a section $D$ with $D^2=g$ which meets $B$ at points $\tilde c_i$ and $\tilde c_j$ above $c_i$ and $c_j$ with $i\ne j$. In this case $\deg M=0$, and 
$$
L\simeq\pi^*M\otimes\cO_B(\tilde c_i+\tilde c_j+A),
$$
where $A$ is an effective divisor of degree $g-2$.

In both cases, $M$ varies in $\Pic^e(C)$ which has dimension $g$, while $A$ varies in a symmetric product $B^{(d)}$ of dimension at most $g-2$. Since there are only finitely many choices for $e$, $\tilde c_i$ and $\tilde c_j$, the bad line bundles lie in a finite union of closed subsets of $\Pic^g(B)$ of dimension at most
$$
g+(g-2)=2g-2<\dim\Pic^g(B)=2g-1.
$$So most $L\in \Pic^g(B)$ satisfies (1) and (2).

Next, we construct the morphism $h\colon\PP(E)\to\PP^1$ having a multiple of $B$ as a fibre. It suffices 
to find an effective divisor disjoint from $B$ and linearly
equivalent to $rB$ for some $r>0$. We will find such a divisor by considering a base change where $\PP(E)$ becomes a product.

After pulling back along $\pi\colon B\to C$, we have
$
\pi^*E\simeq L\oplus\iota^*L.
$ The inverse image of $B$ in $\PP(\pi^*E)$ is the union of the two sections corresponding to the projections onto the two summands. If $L\simeq\iota^*L$, we could identify $\PP(\pi^*E)$ with $B\times\PP^1$ so that these sections become $B\times(1:0)$
and $B\times(0:1)$. We would then have
$$
B\times(1:0)+B\times(0:1)\sim 2(B\times(1:1)).
$$
We can arrange for the two summands to become isomorphic after a further finite \'etale base change by choosing $L$ so that $\iota^*L\otimes L^{-1}$ is torsion. 

In fact, we can impose this condition while keeping (1) and (2).
Indeed, fix $M_0\in\Pic^g(C)$. Since multiplication by $2$ on
the Jacobian of $B$ is surjective, we can choose $L_0\in\Pic^g(B)$
such that $L_0^{\otimes 2}\simeq\pi^*M_0$.
Then $\iota^*L_0\otimes L_0^{-1}$ is $2$-torsion. Hence
$\iota^*L\otimes L^{-1}$ is torsion for every translate
$L=L_0\otimes\alpha$ by a torsion line bundle $\alpha$.
These translates are dense in $\Pic^g(B)$ \cite[\S6]{Mum08},
so we may choose one satisfying (1) and (2).

Let $Y\to B$ be a finite
\'etale cover which makes  $\iota^*L\otimes L^{-1}$ trivial. Over $Y$, the
projective bundle becomes $Y\times\PP^1$ and the two coordinate quotients
give the constant sections at $(1:0)$ and $(0:1)$. Writing
$\rho\colon Y\times\PP^1\to\PP(E)$ for the projection, we have
$$
\rho^*B=Y\times(1:0)+Y\times(0:1)\sim 2(Y\times(1:1)).
$$
Pushing forward by $\rho$, we get
$$
rB\sim 2\rho_*(Y\times(1:1)).
$$where $r=\deg \rho$. 
Let $u,v$ be sections of $\cO_{\PP(E)}(rB)$ with zero divisors $rB$ and $2\rho_*(Y\times(1:1))$, respectively. Since $Y\times(1:1)$ is disjoint from $\rho^{-1}(B)$, the sections have no common zero. Hence $u,v$ define a morphism  $h\colon\PP(E)\to\PP^1_k$ with $h^{-1}(0:1)=rB$. As $B$ is a bisection, $h$ has degree $2r$ on
each fibre of $p$.

\begin{proof}[Proof of \cref{thm:main} in characteristic $0$]
Choose $E$ and $h$ as above. 
By (1) and Nagata's theorem, the minimum self-intersection of a section of $p$ is $g$.
We therefore get a complete family of sections $D_t=s_t(C)$ with $D_t^2=g$.
We check that the conditions of \cref{prop:fibers} hold for the morphism $f=h\circ s\colon T\times C\to \PP^1_k$. 

First, the morphism $f_t=f(t,-)$ is nonconstant for every $t\in T$. Indeed, since $h^{-1}(0:1)=rB$, we have 
$
\deg f_t=r(D_t\cdot B)=rD_t^2=rg>0.$

Second, $f(-,x)$ is nonconstant for every $x\in C$. Since the curves $T\times\{x\}$ are numerically equivalent,
the degree of $f(-,x)$ is independent of $x$. It therefore suffices to consider one $x\in C$. As the sections vary, there is an $x$ such that $s(-,x)$ is nonconstant. The same then holds for $f(-,x)$ since $h$ is finite
on $p^{-1}(x)$. 

Finally, the morphisms $f(-,c_i)$ are different. If $f(-,c_i)=f(-,c_j)$ for some $i\ne j$, then by surjectivity, there is a $t\in T$ with $f(t,c_i)=f(t,c_j)=(0:1)$. But then $D_t$ meets $B$ over both $c_i$ and $c_j$, contradicting (2). This completes the proof.
\end{proof}

\section{Positive characteristic}\label{sec:charp}
In positive characteristic, \cref{thm:main} is in fact quite easy to prove. Using the semiampleness theorem of Keel, we can construct the complete curves inductively. This use of Keel's theorem appears also in the work of Choi (see \cite[Section 4]{Cho23}). 

\begin{proof}[Proof of \cref{thm:main} in positive characteristic]
We use induction on $n$, starting from the case $n=1$, where $F(C,1)=C$. Let $P=(x_1,\ldots,x_{n+1})\in F(C,n+1)$. By induction, there is a complete curve in $F(C,n)$ through $(x_1,\ldots,x_n)$ all of whose projections to $C$ are surjective. Let $B$ be its normalisation and let $b_0\in B$ be a point over $(x_1,\ldots,x_n)$. Write $f_i\colon B\to C$ for the projections and let $\Gamma_i\subset B\times C$ be their graphs, which are pairwise disjoint. Let $q\colon B\times C\to C$ be the second projection.
The normal bundle is given by $N_{\Gamma_i}\cong f_i^*T_C$. This means that
the divisor $M=q^*K_C+\Gamma_1+\cdots+\Gamma_n$ satisfies $M|_{\Gamma_i}\cong \cO_{\Gamma_i}$ for each $i$. Moreover, $$M^2=M\cdot q^*K_C=\sum_{i=1}^n\deg(f_i)(2g-2)>0.$$ Next, let $R$ be a curve in $B\times C$ other than the $\Gamma_i$. If $q|_R$ is not constant, then $q^*K_C\cdot R>0$ and $\Gamma_i\cdot R\ge 0$. If $q|_R$ contracts $R$, then $R=B\times \{c\}$, so $q^*K_C\cdot R=0$ and $\Gamma_i\cdot R>0$. In both cases $M\cdot R>0$. Therefore, $M$ is nef and big. In positive characteristic, $M$ is actually semiample. Indeed, the exceptional locus of $M$ is the disjoint union $\Gamma_1\cup \cdots \cup\Gamma_n$, and $M$ is trivial on each $\Gamma_i$, so $M$ is semiample by Keel's theorem \cite{keel}. It follows that some multiple of $M$ defines a morphism $\varphi\colon B\times C\to S$ with connected fibres to some projective surface $S$, which contracts the exactly the curves $\Gamma_i$ to points $y_1,\ldots,y_n\in S$. Since the fibres of $\varphi$ are connected and the $\Gamma_i$ are pairwise disjoint, $\varphi^{-1}(y_i)=\Gamma_i$ for each $i$.

The point $p_0=(b_0,x_{n+1})\in B\times C$ lies on no $\Gamma_i$, because $f_i(b_0)=x_i\neq x_{n+1}$. So $\varphi(p_0)$ is not one of the points $y_i$. Take a hyperplane section of $S$ through $\varphi(p_0)$ avoiding $y_1,\ldots,y_n$, and let $Z'\subset B\times C$ be an irreducible component of its preimage through $p_0$. This is a complete curve avoiding all $\Gamma_i$. Now the finite map $B\times C\to C^{n+1}$ given by $(f_1,\ldots,f_n,\id)$ sends $Z'$ to a complete curve $Z$ in $C^{n+1}$ which avoids the diagonals and passes through $P$.
\end{proof}

\section{Two applications}\label{sec:applications}
For the proof of \cref{cor:holo}, we will need the following basic lemma.

\begin{lem}\label{lem:graphs}
Let $T,C$ be smooth projective connected complex curves with $g(C)\ge2$. Suppose $f_1,\ldots,f_r\colon T\to C$ are nonconstant and have pairwise disjoint graphs $\Gamma_i\subset T\times C$, with $r\ge1$. Then every holomorphic function on
$(T\times C)\setminus\bigcup_i\Gamma_i$ is constant.
\end{lem}

\begin{proof}
The normal bundle of $\Gamma_i$ is $f_i^*T_C$, so $\Gamma_i^2=\deg(f_i)(2-2g(C))<0$.
Since the graphs are disjoint, their intersection matrix is negative definite. By Grauert's criterion \cite{Gra62} there is a contraction  $\varphi\colon T\times C\to Y$ where $Y$ is a normal compact complex surface, and $\varphi$ is an isomorphism outside the $\Gamma_i$ and contracts the $\Gamma_i$ to finitely many points $p_1,\ldots,p_r$. Any holomorphic function on $(T\times C)\setminus\bigcup_i\Gamma_i$ would give a holomorphic function on $Y-\{p_1,\ldots,p_r\}$, hence on $Y$ by Hartogs' extension theorem. But this extension must be  constant by compactness. 
\end{proof}

\begin{proof}[Proof of \cref{cor:holo}]
The result is clear if $\dim X\ge2$, because in that case the diagonals have codimension at least $2$ in $X^n$, so any holomorphic function must be constant by Hartogs' extension theorem. 

Now suppose $C$ has genus $g\ge 2$ and let $f\colon F(C,n)^{\mathrm{an}}\to\CC$ be a holomorphic function.
Fix a point $P=(c_1,\ldots,c_{n-1})\in F(C,n-1)$. Choose a complete curve in $F(C,n-1)$ passing through $P$, using \cref{thm:main} if $n\ge3$ and taking $C$ itself if $n=2$. Let $T$ be the normalisation of this curve and write 
$h_1,\ldots,h_{n-1}\colon T\to C$ for the induced morphisms.  By construction, the $h_i$ are surjective and their graphs $\Gamma_1,\ldots,\Gamma_{n-1}$ are pairwise disjoint inside $T\times C$. Now, the function 
$(t,y)\mapsto f\bigl(h_1(t),\ldots,h_{n-1}(t),y\bigr)$ 
is a holomorphic function on $(T\times C)\setminus \bigcup_i \Gamma_i$, so it is constant by \cref{lem:graphs}. Restricting to a point of $T$ above $P$ we see that $f(P,y)$ is independent of $y$.

This conclusion holds for every $P\in F(C,n-1)$, so $f$ does not depend on the $n$-th coordinate. Repeating the same argument for the other coordinates shows that $f$ is locally constant, hence constant because $F(C,n)$ is connected.
\end{proof}

We include the following application to the moduli space of curves.

\begin{cor}\label{cor:moduli}
Let $g\ge2$ and $n\ge1$, and let $M_{g,n}\to M_g$ be the forgetful morphism between the coarse moduli spaces over an algebraically closed field $k$ of arbitrary characteristic. Every point of $M_{g,n}$ lies on a complete curve contained in a fibre. Over $\CC$, every holomorphic function on $M_{g,n}^{\mathrm{an}}$ is constant on every fibre.
\end{cor}

\begin{proof}
Fix a smooth projective curve $C$ of genus $g$. The morphism
\[
\mu_C\colon F(C,n)\to M_{g,n},\qquad
(x_1,\ldots,x_n)\mapsto[C;x_1,\ldots,x_n]
\]
maps onto the fibre over $[C]$. Its fibres are the orbits of the finite group $\Aut(C)$. For $n=1$, the image of $F(C,1)=C$ is therefore a complete curve. For $n\ge2$, given a point of the fibre over $[C]$, choose a lift in $F(C,n)$ and a complete curve through the lift by \cref{thm:main}. Its image under $\mu_C$ is a complete curve through the given point, since $\mu_C$ has finite fibres.

Over $\CC$, let $f\colon M_{g,n}^{\mathrm{an}}\to\CC$ be a holomorphic function. Pulling back along $\mu_C^{\mathrm{an}}$ we get a function which must be constant by \cref{cor:holo}. Since $\mu_C$ maps onto the fibre over $[C]$, the restriction of $f$ to that fibre is constant.
\end{proof}

\section{Higher-dimensional varieties}\label{sec:higher}

Throughout this section we work over $\CC$. Let $X$ be a smooth projective variety of dimension $d\ge1$. A first question is to determine the largest dimension of a complete subvariety of $F(X,n)$. One can also ask for the largest dimension we can obtain through a general point, or through every point of $F(X,n)$. 

% The natural analogue of \cref{thm:main} asks whether $F(X,n)$ is covered by $d$-dimensional complete subvarieties. For $d\ge3$ and $n\ge3$ this will hold for trivial reasons but we will see that if $\dim X=2$ or $n=2$, the question is much more subtle.

% \begin{defn}\label{defn:compact-covering}
% Let $X$ be a smooth projective variety of dimension $d\ge1$, and let $n\ge2$ and $m\ge0$ be integers. We say that $F(X,n)$ is \emph{covered by $m$-dimensional complete subvarieties} if every point of $F(X,n)$ lies on an irreducible complete subvariety $Z\subset F(X,n)$ of dimension $m$.
% \end{defn}

% For $d,n\ge2$, it is easy to see that every point of $F(X,n)$ lies on a complete subvariety of dimension $d-1$.

\begin{lem}\label{lem:higher-products}
Let $X$ be a smooth projective variety of dimension $d\ge1$ and let $n\ge2$. Then every point of $F(X,n)$ lies on a complete subvariety of $F(X,n)$ of dimension
\[
\tau(d,n)=(d-1)+(n-2)\left\lfloor\tfrac{d-1}{2}\right\rfloor.
\]
\end{lem}

\begin{proof}
Let $a_1=\lceil\frac{d-1}{2}\rceil$ and $a_i=\lfloor\frac{d-1}{2}\rfloor$ for $i\ge2$, so that $a_i+a_j\le d-1$ for $i\ne j$ and $a_1+\dots+a_n=\tau(d,n)$. Given $P=(x_1,\dots,x_n)\in F(X,n)$, we take
$
Z=Y_1\times\dots\times Y_n$, where $Y_i\ni x_i$ is irreducible of dimension $a_i$ and $Y_1,\dots,Y_n$ are pairwise disjoint. 
For instance, we can take $Y_i$ to be an irreducible component through $x_i$ of the intersection of $d-a_i$ general hyperplanes through $x_i$. Since the $x_i$ are distinct and $a_i+a_j<d$ for $i\ne j$, these intersections are pairwise disjoint.\end{proof}

% To construct these, fix a projective embedding of $X$ and note that, for $1\le r\le d$, the intersection of $X$ with $r$ general hyperplanes through a point $x$ has all its components through $x$ of dimension $d-r$, and misses any given closed subset of dimension less than $r$ not containing $x$. We choose in turn $Y_i$ to be a component through $x_i$ of such an intersection with $r=d-a_i$, missing $Y_1,\dots,Y_{i-1}$ and $x_{i+1},\dots,x_n$. This is possible since $\dim Y_j=a_j<d-a_i$ for $j<i$.

Note that $\tau(d,n)=d-1$ if $d\le2$ or $n=2$, whereas $\tau(d,n)\ge d$ if $d,n\ge3$. 

The next lemmas give two easy cases where we can find complete subvarieties.

\begin{lem}\label{lem:higher-map-to-curve}
Suppose that $X$ admits a nonconstant morphism $f\colon X\to B$ to a curve. Then for every $n\ge2$, a general point of $F(X,n)$ lies on a complete subvariety of $F(X,n)$ of dimension $n(d-1)$.
\end{lem}

\begin{proof} For a general point $P=(x_1,\ldots,x_n)\in F(X,n)$, the points $f(x_i)$ are pairwise distinct. Choose an irreducible component $Y_i$ of the fibre through $x_i$. The $Y_i$ are pairwise disjoint and have dimension $d-1$, so $Y_1\times\cdots\times Y_n$ is a complete subvariety of $F(X,n)$ of dimension $n(d-1)$ through $P$.
\end{proof}

\begin{lem}\label{lem:higher-contraction}
Let $\pi\colon X\times X\to Y$ be a morphism to a projective variety with $\pi(\Delta)=\{y_0\}$. Then every point of $(X\times X)\setminus\pi^{-1}(y_0)$ lies on a complete subvariety of $F(X,2)$ of dimension $2d-1$.
\end{lem}
\begin{proof}
Take inverse images of general hyperplane sections of $Y$.
\end{proof}

In particular, this applies to every point of $F(X,2)$ when $\pi^{-1}(y_0)=\Delta$, as for the contractions in \cite[Theorem~1.8]{CG26} that are isomorphisms outside $\Delta$, and to a general point of $F(X,2)$ when $h^1(\cO_X)>0$, by taking $\pi(x,y)=\mathrm{alb}(x)-\mathrm{alb}(y)$.

The following two examples show that complete surfaces in $F(X,n)$ need not exist, even for surfaces of general type.

\begin{exmp}\label{ex:homology-plane}
Consider a {\em fake projective space} $X$, that is, a smooth projective variety of dimension $d$ with the same Betti numbers as $\PP^d$. Then $F(X,2)$ contains no complete subvariety of dimension $d$. Indeed, for an ample class $h\in H^2(X,\QQ)$ we may write
\[
[\Delta]=\frac{1}{h^d}\sum_{k=0}^d h^k\otimes h^{d-k}.
\]
It follows that $Z\cdot\Delta>0$ for any $d$-dimensional subvariety $Z$ of  $X\times X$. 
\end{exmp}

In particular, for $n=2$ the dimension $\tau(d,2)=d-1$ in \cref{lem:higher-products} cannot be improved in general. Moreover, for $d=2$ then $F(X,n)$ contains no complete surface for any $n\ge2$, since if it did, it would project down to one in $F(X,2)$. 

\begin{exmp}\label{ex:fake-quadric}
Let $X=\Gamma\backslash(\mathbb{H}\times\mathbb{H})$ be a fake quadric, that is, a surface with the same Betti numbers as $\PP^1\times\PP^1$, associated to an irreducible, cocompact, torsion-free lattice $\Gamma\subset\mathrm{PSL}_2(\mathbb{R})\times\mathrm{PSL}_2(\mathbb{R})$. Then a variant of the argument of Example \ref{ex:homology-plane} shows that $F(X,n)$ contains no complete surface for any $n\ge2$. By contrast, $\PP^1\times\PP^1$ has the same rational cohomology ring as $X$ but $F(\PP^1\times\PP^1,2)$ contains complete surfaces by \cref{lem:higher-map-to-curve}.
\end{exmp}
% \begin{proof}
% The invariant Kähler forms on the two factors descend to $(1,1)$-forms on $X$ whose classes $l_1,l_2$ satisfy $l_i^2=0$ and $l_1\cdot l_2>0$, and hence span $H^2(X,\mathbb{R})$. Moreover, $l_i\cdot C>0$ for every curve $C\subset X$. Indeed, if say $l_1\cdot C=0$, then $C$ is the image of $\{c\}\times\mathbb{H}$ for some $c\in\mathbb{H}$, whose stabiliser in $\Gamma$ acts on it cocompactly and is therefore a nonabelian surface group. But $\pr_1$ is injective on $\Gamma$ \cite[Corollary~5.21]{Rag72} and maps this stabiliser into the stabiliser of $c$ in $\mathrm{PSL}_2(\mathbb{R})$, which is abelian.
%
% Since $b_1(X)=0$, the Künneth formula gives
% \[
% [\Delta]=[\mathrm{pt}\times X]+[X\times\mathrm{pt}]+\frac{l_1\otimes l_2+l_2\otimes l_1}{l_1\cdot l_2}
% \]
% in $H^4(X\times X,\mathbb{R})$. If $Z\subset F(X,2)$ is a complete surface, then $Z\cdot[\Delta]=0$, and all four terms, being nonnegative on $Z$, vanish. For the first two this means that neither projection $Z\to X$ is dominant, so $Z=C\times C'$ for curves $C,C'\subset X$. But then $Z\cdot(l_1\otimes l_2)=(l_1\cdot C)(l_2\cdot C')>0$, a contradiction.
% \end{proof}

\subsection{K3 surfaces} For a K3 surface $S$, the nonvanishing of the 2-form $\sigma \in H^0(S,\Omega_S^2)$ gives strong restrictions on complete subvarieties
in $F(S,n)$. We use the following lemma.
\begin{lem}\label{lem:k3-2-form}
Let $S$ be a K3 surface and let $f,g\colon T\to S$ be morphisms from a smooth projective variety such that $f(t)\neq g(t)$ for all $t\in T$. Then $f^*\sigma+g^*\sigma=0$.
\end{lem}

\begin{proof}
Write $p_1,p_2\colon S\times S\to S$ for the projections, 
and $\delta\colon S\to S\times S$ for the diagonal map.
For $\sigma_i=p_i^*\sigma$, the nowhere-vanishing $4$-form $\Omega=\sigma_1\wedge\sigma_2$ induces an isomorphism $H^{0,2}(S\times S)\cong H^2(S\times S,K_{S\times S})$, so there is a unique class $\eta$ satisfying $\delta_*\sigma=\Omega\eta$.
Since $\delta_*\sigma$ is supported on the diagonal, $\eta|_{F(S,2)}=0$. Since $H^{0,1}(S)=0$ and $H^{0,2}(S)=\CC\cdot[\bar\sigma]$, the Künneth formula gives $\eta=a[\bar\sigma_1]+b[\bar\sigma_2]$ for some $a,b\in\CC$. Exchanging the two factors fixes $\delta_*\sigma$ and $\Omega$, hence $\eta$, so $a=b$. Also $a\neq0$ because $p_{1*}\delta_*\sigma=\sigma$. Since $f(t)\ne g(t)$ for every $t\in T$, the morphism $(f,g)\colon T\to S\times S$ factors through $F(S,2)$. Hence $(f,g)^*\eta=0$, which implies  $[\overline{f^*\sigma+g^*\sigma}]=0$ in $H^{0,2}(T)$. Therefore, $f^*\sigma+g^*\sigma=0$ in $H^{2,0}(T)$.
\end{proof}

% \begin{proof}
% Write $p_1,p_2\colon S\times S\to S$ for the projections, 
% and $\delta\colon S\to S\times S$ for the diagonal map.
% For $\sigma_i=p_i^*\sigma$, the nowhere-vanishing $4$-form $\Omega=\sigma_1\wedge\sigma_2$ induces an isomorphism $H^{0,2}(S\times S)\cong H^2(S\times S,K_{S\times S})$, so there is a unique class $\eta$ satisfying $\delta_*\sigma=\Omega\eta$.
% Since $\delta_*\sigma$ is supported on the diagonal, $\eta|_{F(S,2)}=0$. Since $H^{0,1}(S)=0$ and $H^{0,2}(S)=\CC\cdot[\bar\sigma]$, the Künneth formula gives $\eta=a[\bar\sigma_1]+b[\bar\sigma_2]$ for some $a,b\in\CC$. Exchanging the two factors fixes $\delta_*\sigma$ and $\Omega$, hence $\eta$, so $a=b$. Also $a\neq0$ because $p_{1*}\delta_*\sigma=\sigma$. Pulling $\eta$ back along $(f,g)\colon T\to F(S,2)$ now gives $[\overline{f^*\sigma+g^*\sigma}]=0$ in $H^{0,2}(T)$. Therefore, $f^*\sigma+g^*\sigma=0$ in $H^{2,0}(T)$.
% \end{proof}

\begin{prop}\label{prop:k3-disjoint-curves}
Let $S$ be a K3 surface and let $n\ge3$. Then $F(S,n)$ contains a complete surface if and only if $S$ contains two disjoint curves. In particular, $F(S,n)$ contains no complete surface if $S$ has Picard number 1.
\end{prop}

\begin{proof}
If $C,D\subset S$ are disjoint irreducible curves, then $C\times D\times\{x_3\}\times\cdots\times\{x_n\}$ is a complete surface in $F(S,n)$ for any distinct points $x_3,\ldots,x_n\in S\setminus(C\cup D)$.

Conversely, let $Z\subset F(S,n)$ be a complete surface, let $T\to Z$ be a resolution, and let $f_1,\ldots,f_n\colon T\to S$ be the induced morphisms. Fix a nonzero 2-form $\sigma$ on $S$. By \cref{lem:k3-2-form}, $f_i^*\sigma=-f_j^*\sigma$ for $i\neq j$. As $n\ge3$, for distinct $i,j,k$ this gives $f_i^*\sigma=-f_j^*\sigma=f_k^*\sigma=-f_i^*\sigma$, so $f_i^*\sigma=0$ for all $i$. Hence no $f_i$ is dominant, and $Z$ lies in $Y_1\times\cdots\times Y_n$ with $Y_i=f_i(T)$ irreducible of dimension at most 1. Since $\dim Z=2$, some projection $Z\to Y_i\times Y_j$ with $i\neq j$ is surjective. Then $Y_i$ and $Y_j$ are curves, and they are disjoint because $Y_i\times Y_j\subset F(S,2)$.

Finally, if $S$ has Picard number 1, every curve on $S$ is ample, so any two curves meet.
\end{proof}

The case $n=2$ is not covered by \cref{prop:k3-disjoint-curves} and we do not know whether $F(S,2)$ contains a complete surface when $S$ is a very general K3 surface. For elliptic K3 surfaces, this does follow from \cref{lem:higher-map-to-curve}.

\subsection{Cubic threefolds} Here we consider cubic threefolds $X\subset \PP^4$. For these, \cref{lem:higher-map-to-curve,lem:higher-contraction} do not apply, since $\Pic(X)=\mathbb Z$ and the diagonal is not contractible on $X\times X$. 

\begin{prop}\label{prop:cubic-threefold}
Let $X\subset\PP^4$ be a general cubic threefold. Then every point of $F(X,2)$ lies on a complete threefold contained in $F(X,2)$.
\end{prop}

%we construct a complete curve $B\subset(S\times S)\setminus M$ so that the image in $X\times X$ of the universal family of products of lines over $B$ is a complete threefold passing through $(x,y)$. Genericity of $X$ implies the existence of a disjoint pair of lines each containing $x$ resp. $y$, and our $B$ must contain this pair.

\begin{proof}
Let $S$ be the Fano surface of lines on $X$, and write $L_a\subset X$ for the line corresponding to $a\in S$. Let $(x,y)\in F(X,2)$ be a point. When $X$ is general, we may choose a line $L_a$ through $x$ but avoiding $y$, and a line $L_b$ through $y$ disjoint from $L_a$.

If $L_a$ and $L_b$ are disjoint, then the surface $L_a\times L_b\subset X\times X$ does not meet the diagonal.
To get a threefold, we vary $L_a$ and $L_b$ in a complete 1-dimensional family of disjoint pairs of lines. Precisely, if $M\subset S\times S$ denotes the locus of pairs of intersecting lines, we need to find a complete curve $B\subset(S\times S)\setminus M$ through $(a,b)$.

Let $u\colon S\to J(X)$ be the Abel--Jacobi map to the intermediate Jacobian of $X$. Consider the addition map $s\colon S\times S\to J(X)$, $s(a,b)=u(a)+u(b)$, and let $S\times S\xrightarrow{ g }\Sigma\to J(X)$ be its Stein factorisation. We claim that $g(a,b)\not\in g(M)$
and $\dim g(M)\le 2$. 

For the first statement, the tangent bundle theorem for cubic threefolds \cite[Theorem~12.37]{CG72} shows that the differential of $s$ at $(a,b)$ has image $V_{L_a}+V_{L_b}$, where $V_L\subset\CC^5\cong T_0J(X)$ denotes the 2-dimensional subspace corresponding to a line $L\subset\PP^4$, so it is injective when $L_a$ and $L_b$ are disjoint. In particular, $\dim \Sigma=4$ and $(a,b)=g^{-1}(g(a,b))$ since $g$ has connected fibres. Hence $g(a,b)\not\in g(M)$.

For the second, suppose $L_{a'}$ and $L_{b'}$
are two intersecting lines. The plane they span intersects $X$ in a triangle
$L_{a'}+L_{b'}+L_c$ for some residual line $L_c$.
All such plane sections are rationally equivalent, so $s(a',b')=\kappa-u(c)$ for a fixed point $\kappa\in J(X)$. Hence $s(M)$ is contained in $(\kappa-u(S))\cup s(\Delta_S)$ which has dimension $\le 2$. The same holds for $g(M)$ since $\Sigma\to J(X)$ is finite. 

Now take $B$ to be the preimage of a general complete intersection curve in $\Sigma$ passing through $g(a,b)$. Then the $L_{a'}\times L_{b'}$ for $(a',b')\in B$ sweep out the required complete threefold in $F(X,2)$.\end{proof}

%the image of the pair of disjoint lines through $x$ and $y$ constructed above.

%For the second, all triples of coplanar lines on $X$ are rationally equivalent, so if $(a,b)\in M$ lies off the diagonal and $L_c$ is the third line in the plane spanned by $L_a$ and $L_b$, then $s(a,b)=\kappa-u(c)$ for a constant $\kappa\in J(X)$. Now take $B$ to be the preimage of a general complete intersection curve in $\Sigma$ passing through the image of the pair of disjoint lines through $x$ and $y$ constructed above.

\medskip
\noindent\textbf{Acknowledgements.}
We thank Robert Lazarsfeld and Leon Takhtajan for bringing the question solved in \cref{cor:holo} to our attention.

\medskip
\noindent\textbf{AI Disclosure.}
The authors had previously proved special cases of \cref{thm:main} and proved \cref{cor:holo} for regular functions. The main construction in the paper was found by GPT-6.2 Astra and Claude 5.5 Opus, running within the Danus system.


\begin{thebibliography}{Mum08}

\bibitem[BSV26]{BSV26}
A.~Bansal, S.~Sarkar and S.~Vats,
\emph{Tangent bundles of {Q}uot schemes of vector bundles on curves},
preprint (2026),
\href{https://arxiv.org/abs/2609.21287}{\texttt{arXiv:2609.21287}}.

\bibitem[CG26]{CG26}
X.~Chen and F.~Gounelas,
\emph{When is the diagonal contractible?},
Math. Z. \textbf{313} (2026), no.~4, Paper No.~91,
\doilink{10.1007/s00209-026-04099-0}.

\bibitem[CG72]{CG72}
C.~H. Clemens and P.~A. Griffiths,
\emph{The intermediate {J}acobian of the cubic threefold},
Ann. of Math. (2) \textbf{95} (1972), no.~2, 281--356,
\doilink{10.2307/1970801}.

\bibitem[CS26]{CS26}
L.~Chen and N.~Salter,
\emph{Holomorphic maps between configuration spaces of {R}iemann surfaces},
Math. Z. \textbf{312} (2026), no.~2, Paper No.~44,
\doilink{10.1007/s00209-025-03893-6}.

\bibitem[Cho23]{Cho23}
D.~Choi,
\emph{Complete subvarieties of $M_{g,n}$ and a lifting problem},
preprint (2023),
\href{https://arxiv.org/abs/2304.08568}{\texttt{arXiv:2304.08568}}.

\bibitem[FL99]{FL99}
C.~Faber and E.~Looijenga,
\emph{Remarks on moduli of curves},
in: Moduli of curves and abelian varieties, Aspects Math. E33,
Vieweg, Braunschweig, 1999, pp.~23--45,
\doilink{10.1007/978-3-322-90172-9_2}.

\bibitem[Gra62]{Gra62}
H.~Grauert,
\emph{{\"U}ber Modifikationen und exzeptionelle analytische Mengen},
Math. Ann. \textbf{146} (1962), 331--368,
\doilink{10.1007/BF01441136}.

\bibitem[Kee99]{keel}
S.~Keel,
\emph{Basepoint freeness for nef and big line bundles in positive characteristic},
Ann. of Math. (2) \textbf{149} (1999), no.~1, 253--286,
\doilink{10.2307/121025}.

\bibitem[LO18]{LO18}
B. Lehmann, and J.C. Ottem. {\em Positivity of the diagonal}. Adv. in Math. \textbf{335} (2018): 664-695.

\bibitem[Mum08]{Mum08}
D.~Mumford,
\emph{Abelian varieties},
Tata Institute of Fundamental Research Studies in Mathematics, vol.~5,
2nd ed., Oxford University Press, 1974; corrected reprint,
Hindustan Book Agency, New Delhi, 2008.

\bibitem[Nag70]{nagata}
M.~Nagata,
\emph{On self-intersection number of a section on a ruled surface},
Nagoya Math. J. \textbf{37} (1970), 191--196,
\doilink{10.1017/S0027763000013398}.

% \bibitem[Rag72]{Rag72}
% M.~S. Raghunathan,
% \emph{Discrete subgroups of {L}ie groups},
% Ergebnisse der Mathematik und ihrer Grenzgebiete, vol.~68, Springer, Berlin, 1972,
% \doilink{10.1007/978-3-642-86426-1}.

%\bibitem[Tan10]{Tan10}
%M.~Tanabe,
%\emph{Morphisms of closed {R}iemann surfaces and {L}efschetz trace formula},
%Proc. Amer. Math. Soc. \textbf{138} (2010), no.~4, 1295--1303,
%\doilink{10.1090/S0002-9939-09-10210-1}.

%\bibitem[Zaa99]{Zaa99}
%C.~G. Zaal,
%\emph{A complete surface in $M_6$ in characteristic $>2$},
%Compositio Math. \textbf{119} (1999), no.~2, 209--212,
%\doilink{10.1023/A:1001776408994}.

\end{thebibliography}
\end{document}